\documentclass{mcom-l}

\usepackage{amssymb}
\usepackage{graphicx}
\usepackage[hidelinks]{hyperref}
\hypersetup{
  pdftitle={Random Batch Method for System with Signal-Dependent Diffusion: Convergence Rate and Solution Behavior},
  pdfauthor={Jingyuan Hu, Yueying Yang, Li Chen, and Zhiwen Zhang}
}

\newtheorem{theorem}{Theorem}[section]
\newtheorem{lem}[theorem]{Lemma}
\theoremstyle{definition}
\newtheorem{assumption}{Assumption}

\theoremstyle{remark}
\newtheorem{rem}[theorem]{Remark}
\numberwithin{equation}{section}

\newcommand{\R}{\mathbb R}
\newcommand{\E}{\mathbb E}
\newcommand{\Xh}{\widehat{\mathbf X}}
\newcommand{\Xt}{\widetilde{\mathbf X}}
\newcommand{\bx}{\mathbf x}
\newcommand{\by}{\mathbf y}

\newcommand{\normP}[1]{\|#1\|_P}

\begin{document}

\title[Random batch method for signal-dependent diffusion]%
  {Random Batch Method for System with Signal-Dependent Diffusion: Convergence Rate and Solution Behavior}

\author{Jingyuan Hu}
\address{Department of Mathematics, The University of Hong Kong, Pokfulam Road, Hong Kong SAR,
P.R.China}
\email{hujy@connect.hku.hk}

\author{Yueying Yang}
\address{Department of Mathematics, College of Sciences, Shanghai University, Shanghai, P. R. China; School of Business Informatics andMathematics, Universität of Mannheim, Mannheim, Germany}

\author{Li Chen}
\address{School of Business Informatics and Mathematics, University of Mannheim, Mannheim, 68159, Germany}
\email{li.chen@uni-mannheim.de}
\thanks{The research of L. Chen is partly supported by the German Research Foundation (No. 547277619).}

\author{Zhiwen Zhang}
\address{Department of Mathematics, The University of Hong Kong, Pokfulam
Road, Hong Kong SAR, P.R.China; Materials Innovation Institute for Life Sciences and Energy
(MILES), HKU-SIRI, Shenzhen, 518045, P.R. China}
\email{zhangzw@hku.hk}
\thanks{The research of Z. Zhang was partially supported by the National Natural Science Foundation of China (Projects 92470103 and 12171406), the Hong Kong RGC Grant (Projects 17304324 and 17300325), the Seed Funding Programme for Basic Research (HKU), and the Hong Kong RGC Research Fellow Scheme 2025.}

\date{}

\begin{abstract}
We investigate the random batch method for interacting particle systems with nonlocal nonlinear diffusion. The nonlocal diffusion coefficient for each particle is
approximated using only particles within the same randomly chosen batch,
reducing the cost of evaluating interactions. We establish mean-square
estimates for the continuous-time systems and their explicit
Euler--Maruyama schemes separately. Under suitable strong convexity conditions, the mean-square error is bounded uniformly in time for both the continuous systems and the Euler schemes. Furthermore, we carry out numerical experiments for signal-dependent Keller--Segel systems using the random batch method, considering a singular Bessel kernel and vanishing background diffusion. The results illustrate the critical-mass phenomenon predicted by the theory on bounded domains.
\end{abstract}

\maketitle

\section{Introduction}
\label{sec:ct-introduction}

In this paper, we investigate the random batch method (RBM) for the following interacting $P$-particle system:
\begin{equation}\label{ct:full}
 \begin{aligned}
  \mathrm d\mathbf X_j(t)
  &=-\nabla V(\mathbf X_j(t))\,\mathrm dt\\
  &\quad+
  \sqrt{
   2f\left(
    \frac{1}{P-1}
    \sum_{k=1,\,k\ne j}^{P}
    K(\mathbf X_j(t)-\mathbf X_k(t))
   \right)+2\sigma
  }\,\mathrm d\mathbf W_j(t),
 \end{aligned}
\end{equation}
where $j=1,\ldots,P$, $V$ is an external drift potential, $K$ is an interaction kernel,
$f$ describes the response of the diffusion coefficient, and $\sigma\ge0$ is the background diffusion coefficient. The initial conditions are independent and identically distributed random variables $\mathbf X_j(0)=\mathbf X_j^{(0)}$ with common law \(u_0\). $\mathbf X_j(t)\in\mathbb R^d$
is the position of particle $j$ at time $t$, and
$\{\mathbf W_j\}_{j=1}^{P}$ are independent standard
$d$-dimensional Brownian motions. The interacting particle system \eqref{ct:full} shares the micro-local structures of many interesting models. For example, the local-sensing Keller-Segel system \cite{burger2021delayed,desvillettes2023weak,keller1970initiation} and the Shigesada-Kawasaki-Teramoto system \cite{chen2021rigorous,chen2004analysis,shigesada1979spatial} for multi-species.

The corresponding mean-field limit of \eqref{ct:full} is
\begin{equation}\label{intro:continuum}
 \partial_tu=\nabla\cdot(u\nabla V)+\Delta\bigl((f(v)+\sigma)u\bigr),
 \qquad v=K*u,
\end{equation}
with initial condition $u(x,0)=u_0(x)$.
In the signal-dependent Keller-Segel system, $f(v)=e^{-v}$ represents exponential motility, and $K$ is the Green's function kernel of $-\Delta+I$. In contrast to the classical Keller--Segel system, which may exhibit finite-time blow-up for supercritical initial data, the local-sensing system admits unbounded solutions only through infinite-time growth. This distinctive behavior has attracted considerable research interest in recent years. In two-dimensional bounded domains with no-flux boundary conditions,
Fujie and Jiang~\cite{fujie2020global} established global classical
solvability, boundedness and convergence to equilibrium below
the relevant mass threshold, and infinite-time blow-up for
certain supercritical radial initial data. For fully parabolic local-sensing models,
Burger et al.~\cite{burger2021delayed} proved global weak
existence for exponential motility and arbitrary mass,
while Desvillettes et al.~\cite{desvillettes2023weak}
treated more general motilities and logistic growth terms.
For a related whole-space system with positive background diffusion,
Bol, Chen, and Li~\cite{bol2026two} studied well-posedness and
mean-field derivation using mollified interaction kernels. For further analytical results on local-sensing Keller-Segel system, we refer to \cite{bol2026two} and the references therein. In the SKT cross-diffusion system for two species, $f(v)=v$ and $K$ are the Dirac-delta distributions. Its microscopic derivation
in~\cite{chen2021rigorous} is given by a modulated interacting particle system.
Burger, Ha{\v{s}}kovec, and Wolfram~\cite{burger2013individual}
studied direct aggregation through density-suppressed stochasticity,
including mean-field equations, steady states, and their stability.
Related density-dependent diffusion in velocity space appears
in kinetic flocking~\cite{duan2010kinetic}.

Several numerical approaches have also been used to study
these and related systems. Chen et al.~\cite{chen2021rigorous}
used Euler--Maruyama particle simulations to investigate
species segregation in cross-diffusion models.
Burger et al.~\cite{burger2013individual} presented particle
and continuum simulations of density-suppressed aggregation.
For local-sensing chemotaxis, Herda, Trescases, and
Zurek~\cite{herda2025finite} developed a finite volume scheme
preserving mass, nonnegativity, and entropy dissipation,
and numerically investigated the quasi-stationary signal limit
and the instability of homogeneous states. We aim to develop and analyze an RBM approximation of
\eqref{ct:full} for the numerical study of signal-dependent diffusion.

The RBM was introduced by Jin, Li, and Liu~\cite{jin2020random}. It reduces the computational cost of particle interactions by replacing full interactions with interactions within small
random batches. In this work, they established error estimates under suitable
regularity and confinement assumptions. Further applications of RBM include multi-species systems~\cite{daus2022random},
particles with disparate species and weights~\cite{jin2021convergence},
sampling with replacement~\cite{cai2026convergence},
and L{\'e}vy-driven systems~\cite{liu2025random},
as well as variance reduction through control
variates~\cite{pareschi2024reduced}.
The mean-field approximation discussion of RBM was studied
in~\cite{huang2025mean,jin2022mean,li2025propagation}, while its time-discrete version was analyzed by
Ye and Zhou~\cite{ye2024discrete}.
For systems in which particle interactions enter the diffusion
coefficient, Guo, He, and Li~\cite{guo2023explicit} established error
estimates for an explicit approximation and its random batch
counterpart, identifying a mean-square error contribution of order
$1/p$ associated with batching the diffusion interactions.

For \eqref{ct:full}, the random batch approximation reads
\begin{equation}\label{ct:rbm}
 \begin{aligned}
  \mathrm d\widetilde{\mathbf X}_j(t)
  &=-\nabla V(\widetilde{\mathbf X}_j(t))\,\mathrm dt\\
  &\quad+
  \sqrt{
   2f\left(
    \frac{1}{p-1}
    \sum_{k\in C_{\xi_n}(j),\,k\ne j}
    K\bigl(\widetilde{\mathbf X}_j(t)
           -\widetilde{\mathbf X}_k(t)\bigr)
   \right)+2\sigma
  }\,\mathrm d\mathbf W_j(t),
 \end{aligned}
\end{equation}
for $t\in[t_n,t_{n+1})$, where $t_n=n\tau$ and
$2\le p\le P$ with $p\mid P$.
Here $\xi_n$ is a uniformly sampled partition into batches of
size $p$, and $C_{\xi_n}(j)$ is the batch containing particle $j$.
The partitions are independent across steps and independent of
the initial data and Brownian motions.
Both systems share the initial conditions and Brownian motions.
The batch signal is unbiased at a fixed configuration, although
the nonlinear diffusion response need not be.

Under global Lipschitz assumptions and positive background diffusion,
we establish finite-time mean-square comparison estimates for both
the continuous RBM system \eqref{ct:rbm} and its temporal discretization.
Under strong convexity of the external potential, the mean-square
comparison bounds are uniform in time. For the continuous systems,
$r>\alpha$ gives a bound of $C(p^{-1}+\tau)$, where $r$ is the convexity
constant and $\alpha$ measures the sensitivity of the diffusion to
particle displacements. For the Euler schemes, $2r>\alpha$ and the
step-size restriction in Assumption~\ref{a-strong} yield a bound of $C/p$.
These estimates quantify the batching error relative to the
full particle system or its corresponding Euler scheme. These two results are presented in Theorem~\ref{ct:main} and Theorem~\ref{thm-finite}.

Our numerical experiments examine mass-dependent concentration and spreading
with instantaneous signals in periodic and whole-space cases.
On the periodic domain, we examine different total masses while keeping the shape
of the initial density fixed. At lower mass, the density spreads toward
the uniform state. At intermediate mass, the peak density initially
rises and then falls as the distribution approaches a constant state. At
higher mass, the peak density continues to grow over the observed time
interval. In the comparison of the periodic and the whole-space case, with a fixed supercritical mass, numerical tests show that the median radius
decreases in both cases. However, the outer
quantile radius decreases in the periodic domain, but increases
in the whole space, where the tail spreads as the core concentrates.
Both sets of experiments use Green kernels with a logarithmic
singularity at the origin and zero background diffusion, extending
the numerical investigation beyond the assumptions of our error analysis.

The paper is organized as follows. Section~\ref{sec:ct-estimates}
introduces the random batch notation and proves finite-time and uniform-in-time comparison estimates for the continuous systems. Section~\ref{sec:discrete-analysis} establishes
finite-time and uniform-in-time error estimates for the Euler schemes.
Section~\ref{sec-experiments} applies the random batch method and presents numerical experiments with singular
Green kernels and vanishing background diffusion.

\section{Continuous-time analysis of the random batch system}
\label{sec:ct-estimates}

This section establishes the continuous-time comparison between the
full-particle system and its random batch approximation. We first
introduce the batch notation and probabilistic framework, and state the
assumptions used in both the continuous and discrete analyses. We then
present the comparison theorem (Theorem~\ref{ct:main}) and prove it using moment bounds and
estimates of particle increments within each batch interval. Under strong convexity with $r>\alpha$, the error estimate holds uniformly in time.

\subsection{Random batch systems and notation}\label{sec:rbm-notation}

Let $P$ be the number of particles, $d$ the spatial dimension, $T>0$
the final time, and $\tau>0$ the partition refresh interval.
Write $t_n=n\tau$ and, when considering a finite time grid, assume
$N_T=T/\tau\in\mathbb N$. Let $2\le p<P$ with $p\mid P$. When $p=P$, each batch signal equals the full signal and the coupled systems coincide.
At time $t_n$, draw a uniform partition $\xi_n$ into batches of size
$p$, and denote the batch containing particle $j$ by $C_{\xi_n}(j)$.
For a configuration $\bx\in(\R^d)^P$, use the same nonself
normalization as in the discrete analysis below:
\begin{equation}\label{ct:signals}
\begin{aligned}
 A_j(\bx)&=\frac1{P-1}\sum_{k=1,\,k\ne j}^P K(\bx_j-\bx_k),\\
 B_{\xi,j}(\bx)&=\frac1{p-1}
       \sum_{k\in C_\xi(j),\,k\ne j}K(\bx_j-\bx_k).
\end{aligned}
\end{equation}
Write $A(\bx)=(A_j(\bx))_{j=1}^P$ and $B_\xi(\bx)=(B_{\xi,j}(\bx))_{j=1}^P$ for the two vectors in $\R^P$ collecting the scalar signals at all particles.
Set $g(u)=\sqrt{2f(u)+2\sigma}$ and
$\normP{\bx}^2=P^{-1}\sum_{j=1}^P|\bx_j|^2$.
With this notation, the diffusion coefficient in \eqref{ct:full}
is $g(A_j(\mathbf X(t)))$.
For $t\in[t_n,t_{n+1})$, the random batch system is
\begin{equation}\label{ct:batch}
 \mathrm d\Xt_j(t)
 =-\nabla V(\Xt_j(t))\,\mathrm dt
   +g(B_{\xi_n,j}(\Xt(t)))\,\mathrm d\mathbf W_j(t),
 \qquad \Xt_j(0)=\mathbf X_j^{(0)}.
\end{equation}
Here $j=1,\ldots,P$. We write $\mathbf X(t)=(\mathbf X_j(t))_{j=1}^P$
and $\Xt(t)=(\Xt_j(t))_{j=1}^P$ for the two configurations and
$\Xt^{(n)}$ for the Euler approximation of $\Xt(t_n)$.

We work on a common probability space with the coupling specified in
Assumption~\ref{a-coupling} below. At each refresh time $t_n$, define
\begin{equation}\label{ct:filtration}
 \mathcal H_n=\sigma\bigl(\mathbf X^{(0)},\xi_0,\ldots,\xi_{n-1},
       \mathbf W_j(s):1\le j\le P,\ 0\le s\le t_n\bigr),
 \qquad \mathcal G_n=\mathcal H_n\vee\sigma(\xi_n).
\end{equation}
Here $\mathcal H_n$ is the $\sigma$-algebra generated by the history
of the system up to $t_n$ before drawing $\xi_n$, while
$\mathcal G_n$ is obtained by additionally including the current
partition $\xi_n$.
The configurations at $t_n$ are $\mathcal H_n$-measurable, the fresh
partition is independent of $\mathcal H_n$, and Brownian increments
after $t_n$ are independent of ${\mathcal G_n}$.
Within each interval, the filtration also includes the Brownian paths
up to the current time; the usual completion is understood.
The Gaussian vectors in the Euler schemes can be realized as
\begin{equation}\label{ct:increments}
 \mathbf Z_j^{(n)}
 =\frac{\mathbf W_j(t_{n+1})-\mathbf W_j(t_n)}{\sqrt\tau}.
\end{equation}

\subsection{Common and additional assumptions}\label{sec:assumptions}

Assumptions~\ref{a-model} and~\ref{a-coupling} suffice for the
finite-time comparisons. Only the Euler schemes require the step-size
bound in Assumption~\ref{a-model}. For uniform-in-time bounds we also
use Assumption~\ref{a-strong}. All model constants are independent of $P,p,\tau,T$.

\begin{assumption}\label{a-model}
The interaction kernel $K:\R^d\to\R$ satisfies $K(0)=0$ and
\begin{equation}
 |K(x)-K(y)|\le L_K|x-y|\quad\text{for all }x,y\in\R^d,
\end{equation}
where $L_K\ge0$. The signal response $f:\R\to[0,\infty)$ is globally
Lipschitz with constant $L_f\ge0$. The background diffusion coefficient
satisfies $\sigma>0$.
Thus $f(u)\le f_0+L_f|u|$, where $f_0=f(0)$.

The external potential $V\in C^2(\R^d)$ satisfies, for some $\kappa>0$,
\begin{equation}\label{lip-v}
 |\nabla V(x)-\nabla V(y)|\le\kappa|x-y|
 \quad\text{for all }x,y\in\R^d.
\end{equation}
Set $b_0=|\nabla V(0)|$. For the Euler schemes, we require
$0<\tau\le(1+\kappa^2)^{-1}$, which implies $\tau\le1$ and
$\kappa^2\tau\le1$.
\end{assumption}

\begin{assumption}\label{a-coupling}
The full and random batch systems start from the same initial
configuration $\mathbf X(0)=\Xt(0)=\mathbf X^{(0)}$, with
\begin{equation}
 \frac1P\sum_{j=1}^P\E|\mathbf X_j^{(0)}|^2\le M_0.
\end{equation}
Here $M_0<\infty$ is independent of $P$. The comparison estimates
allow dependence among the initial particle positions.

Let $\{\mathbf W_j\}_{j=1}^P$ be independent standard $d$-dimensional
Brownian motions. Both systems use this family, which is independent
of $\mathbf X^{(0)}$.
The Euler schemes \eqref{full-euler} and \eqref{batch-euler} likewise
start from $\Xh^{(0)}=\Xt^{(0)}=\mathbf X^{(0)}$ and share the
independent standard Gaussian increments $\mathbf Z_j^{(n)}$
defined in \eqref{ct:increments}.

At each $t_n$, we draw $\xi_n$ uniformly from all partitions of
$\{1,\ldots,P\}$ into batches of size $p$. The partitions are mutually
independent, and the entire sequence is independent of the initial
configuration and Brownian motions jointly. The random batch system
uses $\xi_n$ throughout $[t_n,t_{n+1})$ and its Euler scheme uses
$\xi_n$ for the update from step $n$ to step $n+1$.
\end{assumption}

Under Assumptions~\ref{a-model} and~\ref{a-coupling}, the coefficients
are globally Lipschitz for each fixed partition. The continuous systems
therefore have unique strong solutions, concatenated at partition times.

To state the additional conditions for uniform error bounds, set
$\alpha=2dL_f^2L_K^2/\sigma$.

\begin{assumption}\label{a-strong}
The external potential $V$ is strongly convex with constant $r>0$, i.e.,
\begin{equation}\label{strong-v}
 (x-y)\cdot\big(\nabla V(x)-\nabla V(y)\big)
 \ge r|x-y|^2\quad\text{for all }x,y\in\R^d.
\end{equation}
For the continuous systems, we require $r>\alpha$ and allow any
refresh interval $\tau>0$. For the Euler schemes, we require $2r>\alpha$ and
\begin{equation}\label{uniform-step-cap}
 0<\tau\le\tau_0(r,\kappa,\alpha)
 :=\min\left\{\frac{1}{1+\kappa^2},\frac{2}{r+\kappa},\frac{2r-\alpha}{4r^2}\right\}.
\end{equation}
\end{assumption}

Together, \eqref{lip-v} and \eqref{strong-v} imply $0<r\le\kappa$.
Of the conditions in Assumption~\ref{a-strong}, only \eqref{strong-v}
is needed to bound the continuous-time moments uniformly in time.

\subsection{Main comparison results}

Define the continuous-time mean-square error by $D(t)=\E\normP{\mathbf X(t)-\Xt(t)}^2$.

\begin{theorem}\label{ct:main}
Under Assumptions~\ref{a-model} and~\ref{a-coupling}, there exists
a constant $C>0$ independent of $P,p,\tau,T$ such that the mean-square
error between the continuous-time systems \eqref{ct:full} and
\eqref{ct:batch} satisfies
\begin{equation}\label{ct:finite-error}
 \sup_{0\le t\le T}D(t)
 \le CT(1+T)e^{({4\kappa+2\alpha+1})T}
       \left(\frac1p+\tau e^{(4\kappa^2+3)\tau}\right).
\end{equation}
If, in addition, $V$ satisfies \eqref{strong-v} with $r>\alpha$
as in Assumption~\ref{a-strong}, then for every $\tau>0$,
\begin{equation}\label{ct:convex-error}
 \sup_{t\ge0}D(t)\le C\left(\frac1p+\tau\right).
\end{equation}
The constants may depend on $d,L_K,L_f,\sigma,f_0,\kappa,b_0,M_0$,
and, in the second estimate, on $r$ and the inverse gap $(r-\alpha)^{-1}$.
\end{theorem}

The continuous-time bound \eqref{ct:convex-error} includes the
contribution of particle motion during a batch interval of length $\tau$.
For the two Euler schemes, Theorem~\ref{thm-finite} gives a finite-time
bound of $C_T/p$ and, under the Euler conditions in
Assumption~\ref{a-strong}, a uniform-in-time bound of $C/p$.

Throughout this section, $C$ may change from line to line and depends
only on the model parameters and the indicated initial moment bounds,
not on $P,p,\tau,T$. Conditional estimates are understood almost surely.

\subsection{Signal estimates and moment bounds}

{For a fixed configuration, or conditionally on one independent of the fresh partition, uniform sampling without replacement gives}

\begin{equation}\label{ct:sampling}
 \E_\xi B_{\xi,j}(\bx)=A_j(\bx),\qquad
 \frac1P\sum_j\E_\xi|B_{\xi,j}(\bx)-A_j(\bx)|^2
       \le\frac{8L_K^2}{p}\normP{\bx}^2.
\end{equation}
The expectation here averages uniformly over all possible partitions.
{Indeed, the $p-1$ neighbors of $j$ form a uniform sample from the other $P-1$ particles.
Writing $a_{j,k}=K(\bx_j-\bx_k)$ and $\mu_j=A_j(\bx)$, the sample mean has expectation $\mu_j$ and variance
\begin{equation}
 \E_\xi|B_{\xi,j}(\bx)-\mu_j|^2
 =\frac{P-p}{(p-1)(P-2)(P-1)}\sum_{k\ne j}|a_{j,k}-\mu_j|^2.
\end{equation}
Dropping the centering in the sum gives an upper bound. Averaging over $j$ and using
$\sum_{j,k}|\bx_j-\bx_k|^2\le 2P\sum_j|\bx_j|^2$ gives the second estimate in \eqref{ct:sampling},
since $2P/((P-1)(p-1))\le8/p$.}

For $S=A$ and for $S=B_\xi$ with any fixed partition $\xi$, the signal and diffusion response satisfy the following estimates:
\begin{equation}\label{ct:signal-stability}
 \frac1P\sum_j|S_j(\bx)-S_j(\by)|^2
 \le4L_K^2\normP{\bx-\by}^2,\qquad
 |g(u)-g(v)|^2\le\frac{L_f^2}{2\sigma}|u-v|^2.
\end{equation}
To prove the first inequality in \eqref{ct:signal-stability}, put
$\mathbf e_j=\bx_j-\by_j$. For $A$, Jensen's inequality and the
Lipschitz bound on $K$ yield
\begin{equation}
 \frac1P\sum_j|A_j(\bx)-A_j(\by)|^2
 \le\frac{L_K^2}{P(P-1)}\sum_j\sum_{k\ne j}|\mathbf e_j-\mathbf e_k|^2
 \le 4L_K^2\normP{\bx-\by}^2.
\end{equation}
The last step uses $|\mathbf e_j-\mathbf e_k|^2\le
2|\mathbf e_j|^2+2|\mathbf e_k|^2$. Each index appears $P-1$ times
in each position of the ordered pairs. For $B_\xi$, the same argument
applies to ordered pairs within each batch.
{Indeed, each index occurs as a neighbor exactly $p-1$ times, so for arbitrary scalars $b_k$,
\begin{equation}\label{ct:counting}
 \frac1{P(p-1)}\sum_j\sum_{k\in C_\xi(j),\,k\ne j}b_k=\frac1P\sum_k b_k.
\end{equation}
Taking $b_k=|\mathbf e_k|^2$ gives the required count. For the second inequality in \eqref{ct:signal-stability}, use $|g(u)-g(v)|=2|f(u)-f(v)|/(g(u)+g(v))$ and $g(u)+g(v)\ge2\sqrt{2\sigma}$.}

We adapt the RBM moment estimates in~\cite{jin2022mean,jin2020random}
to signal-dependent diffusion and kernels with linear growth.

\begin{lem}\label{ct:moments}
Let $\mathbf Y$ denote either continuous-time configuration $\mathbf X$
or $\Xt$. For $k\ge2$, define its averaged $k$th moment by
$m_k(t)=P^{-1}\sum_j\E|\mathbf Y_j(t)|^k$.
If $m_k(0)\le M_{0,k}$ uniformly in $P$, then
\begin{equation}\label{ct:moment-finite}
 m_k(t)\le C(1+t)e^{{(k\kappa+2k-3)t}}.
\end{equation}
If $V$ additionally satisfies \eqref{strong-v} with $r>0$, then
\begin{equation}\label{ct:moment-uniform}
\begin{gathered}
 \sup_{t\ge0}m_k(t)\le C,\\
 \E\left[\frac1P\sum_j|\Xt_j(t)|^k\,\middle|\,\mathcal H_n\right]
 \le e^{-c_k(t-t_n)}\frac1P\sum_j|\Xt_j(t_n)|^k+C,
\end{gathered}
\end{equation}
where $c_k>0$ and the second estimate holds for $t_n\le t\le t_{n+1}$.
For $k=2$, Assumption~\ref{a-coupling} provides the
initial moment bound.
\end{lem}

\begin{proof}
For $S=A$ or $B_\xi$, define the corresponding average of neighboring
radii by $a_j=(P-1)^{-1}\sum_{l\ne j}|\mathbf Y_l|$ or
$a_j=(p-1)^{-1}\sum_{l\in C_\xi(j),\,l\ne j}|\mathbf Y_l|$.
Since $K(0)=0$, $|S_j(\mathbf Y)|\le L_K(|\mathbf Y_j|+a_j)$.
For every $q\ge1$, Jensen's inequality and the same counting identity
give $P^{-1}\sum_j a_j^q\le P^{-1}\sum_j|\mathbf Y_j|^q$.
It\^o's formula therefore yields, away from partition times,
\begin{equation}\label{ct:ito-moment}
\begin{aligned}
 m_k'(t)=\frac{k}{P}\sum_j\E\Big[
 &-|\mathbf Y_j|^{k-2}\mathbf Y_j\cdot\nabla V(\mathbf Y_j)\\
 &+(k+d-2)|\mathbf Y_j|^{k-2}(f(S_j(\mathbf Y))+\sigma)
 \Big].
\end{aligned}
\end{equation}
The drift has linear growth. For the diffusion term, use
$f(S_j)\le f_0+L_fL_K(|\mathbf Y_j|+a_j)$ and, for $k>2$,
$|\mathbf Y_j|^{k-2}a_j\le
\frac{k-2}{k-1}|\mathbf Y_j|^{k-1}+\frac1{k-1}a_j^{k-1}$.
For $k=2$, the corresponding product is simply $a_j$.
{The drift contributes at most $k\kappa m_k$ plus a multiple of the averaged $(k-1)$st power.
All remaining terms are bounded after averaging by the mean of $C_k(1+|\mathbf Y_j|^{k-1})$.
Since $k\ge2$, Young's inequality gives $C_k(1+x^{k-1})\le(2k-3)x^k+C$ for $x\ge0$.
Hence $m_k'\le(k\kappa+2k-3)m_k+C$, and integration gives \eqref{ct:moment-finite}.}

Under strong convexity,
$\mathbf y\cdot\nabla V(\mathbf y)\ge r|\mathbf y|^2-b_0|\mathbf y|$.
All remaining terms have degree at most $k-1$ in the particle radii.
Young's inequality absorbs them into half of the negative term
$-krm_k$, so that
\begin{equation}\label{ct:moment-dissipation}
 m_k'(t)\le-\frac{kr}{2}m_k(t)+C.
\end{equation}
The same calculation conditional on ${\mathcal G_n}$ holds on each
fixed-batch interval, with constants independent of the partition.
Integration and then conditioning on $\mathcal H_n$ prove the
conditional estimate in \eqref{ct:moment-uniform}; iteration proves
the unconditional bound. Localization justifies taking expectations
in It\^o's formula, and the resulting moment bounds allow the
localization to be removed.
\end{proof}

\begin{lem}\label{ct:local-increments}
For $t_n\le t\le t_{n+1}$, the increment of the random batch process
over $[t_n,t]$ satisfies
\begin{equation}\label{ct:increment-general}
 \E\left[\normP{\Xt(t)-\Xt(t_n)}^2\,\middle|\,\mathcal H_n\right]
 \le C\tau e^{(4\kappa^2+3)\tau}
          (1+\normP{\Xt(t_n)}^2).
\end{equation}
Under the additional strong-convexity condition \eqref{strong-v},
\begin{equation}\label{ct:increment-convex}
 \E\left[\normP{\Xt(t)-\Xt(t_n)}^2\,\middle|\,\mathcal H_n\right]
 \le C\tau(1+\normP{\Xt(t_n)}^2).
\end{equation}
\end{lem}

\begin{proof}
Write $z=\normP{\Xt(t_n)}^2$ and denote the conditional expectation
on the left by $u(t)$. The batch-counting identity gives
$P^{-1}\sum_j|B_{\xi,j}(\bx)|\le2L_K\normP{\bx}$.
Consequently, the averaged It\^o correction satisfies
\begin{equation}\label{ct:diffusion-growth}
 \frac dP\sum_j g(B_{\xi,j}(\bx))^2
 \le2d(f_0+\sigma)+4dL_fL_K\normP{\bx}
 \le C+\normP{\bx}^2.
\end{equation}
For $\boldsymbol\delta_j=\Xt_j(t)-\Xt_j(t_n)$, the drift contribution
is bounded by
$-2\boldsymbol\delta_j\cdot\nabla V(\Xt_j(t))
\le|\boldsymbol\delta_j|^2+2b_0^2+2\kappa^2|\Xt_j(t)|^2$.
Using $\E[\normP{\Xt(t)}^2\mid\mathcal H_n]\le2u(t)+2z$
in It\^o's formula gives
\begin{equation}\label{ct:increment-ode}
 u'(t)\le(4\kappa^2+3)u(t)+C(1+z),\qquad u(t_n)=0.
\end{equation}
Integration proves \eqref{ct:increment-general}.
For $\tau\le1$, its exponential factor is bounded by a model constant.
For $\tau>1$, the conditional bound in \eqref{ct:moment-uniform}
and $u(t)\le2\E[\normP{\Xt(t)}^2\mid\mathcal H_n]+2z$
give $u(t)\le C(1+z)\le C\tau(1+z)$.
This proves \eqref{ct:increment-convex} for all $\tau>0$.
\end{proof}

\subsection{Proof of the continuous-time comparison}

\begin{proof}[Proof of Theorem~\ref{ct:main}]
Let $\mathbf e(t)=\mathbf X(t)-\Xt(t)$.
It\^o's formula, the common initial data, and synchronous coupling give
\begin{equation}\label{ct:error-identity}
\begin{aligned}
 D'(t)&=-\frac2P\sum_j\E\left[
 \mathbf e_j(t)\cdot(\nabla V(\mathbf X_j(t))-\nabla V(\Xt_j(t)))\right]\\
 &\quad+\frac dP\sum_j\E|g(A_j(\mathbf X(t)))-g(B_{\xi_n,j}(\Xt(t)))|^2
\end{aligned}
\end{equation}
for almost every $t\in(t_n,t_{n+1})$.
The current configuration $\Xt(t)$ depends on $\xi_n$; we therefore
apply the sampling estimate only after freezing the configuration at
$t_n$. Define $R_\xi=B_\xi-A$, with the norm of this signal vector
also understood as the normalized particle norm. By
\eqref{ct:signal-stability},
\begin{equation}\label{ct:residual-stability}
 \normP{R_\xi(\bx)-R_\xi(\by)}^2
 \le16L_K^2\normP{\bx-\by}^2.
\end{equation}
Let $m(t)=\E\normP{\Xt(t)}^2$ and
$\delta_n(t)=\E\normP{\Xt(t)-\Xt(t_n)}^2$.
Independence of $\xi_n$ and $\Xt(t_n)$, followed by
\eqref{ct:sampling}, yields
\begin{equation}\label{ct:frozen-error}
 \E\normP{R_{\xi_n}(\Xt(t))}^2
 \le2\E\normP{R_{\xi_n}(\Xt(t_n))}^2
      +32L_K^2\delta_n(t)
 \le\frac{16L_K^2}{p}m(t_n)+32L_K^2\delta_n(t).
\end{equation}
Split the signal difference into
$A(\mathbf X(t))-A(\Xt(t))-R_{\xi_n}(\Xt(t))$.
The two bounds in \eqref{ct:signal-stability} and
\eqref{ct:frozen-error} imply
\begin{equation}\label{ct:noise-bound}
 \frac dP\sum_j\E|g(A_j(\mathbf X(t)))-g(B_{\xi_n,j}(\Xt(t)))|^2
 \le2\alpha D(t)+\frac{8\alpha}{p}m(t_n)
                +16\alpha\delta_n(t).
\end{equation}
The drift Lipschitz bound and \eqref{ct:increment-general} then give
\begin{equation}\label{ct:error-differential}
 D'(t)\le(2\kappa+2\alpha)D(t)
 +C(1+m(t_n))\left(\frac1p+\tau e^{(4\kappa^2+3)\tau}\right).
\end{equation}
By \eqref{ct:moment-finite}, $1+m(t_n)\le C(1+T){e^{(2\kappa+1)T}}$
for $t_n\le T$. Since $D(0)=0$, integration across the partition
intervals and Gronwall's inequality prove \eqref{ct:finite-error}.

If $V$ is strongly convex and $r>\alpha$, the drift term in
\eqref{ct:error-identity} is at most $-2rD(t)$.
By \eqref{ct:moment-uniform} and \eqref{ct:increment-convex},
$m(t_n)\le C$ and $\delta_n(t)\le C\tau$, with the same constants on
every batch interval. Substitution into \eqref{ct:noise-bound} and
\eqref{ct:error-identity} gives, for almost every $t\in(t_n,t_{n+1})$,
\begin{equation}\label{ct:error-convex-differential}
 D'(t)+2(r-\alpha)D(t)\le C\left(\frac1p+\tau\right).
\end{equation}
Let $\lambda=2(r-\alpha)>0$. Multiplying by $e^{\lambda t}$ and
integrating from $0$ to $t$, using $D(0)=0$ and continuity at the
partition times, yields
$D(t)\le C\lambda^{-1}(1-e^{-\lambda t})(p^{-1}+\tau)$.
Taking the supremum over $t\ge0$ proves \eqref{ct:convex-error}.
\end{proof}

\section{Numerical analysis of the random batch method}
\label{sec:discrete-analysis}

{This section compares the Euler schemes for the full particle system
and its random batch approximation. We introduce the discrete updates and
state the assumptions for the mean-square comparison. The main theorem (Theorem~\ref{thm-finite})
bounds the error on a finite time interval and, under additional convexity
and step-size conditions, uniformly in time. Its proof combines stability
of the Euler map and second-moment estimates with a one-step error identity.}

\subsection{Discrete systems and notation}\label{sec-discrete-systems}

{With the grid and diffusion response defined in Section~\ref{sec:rbm-notation}, the signals in \eqref{ct:signals}, and the increments in \eqref{ct:increments}, the full Euler update reads}

\begin{equation}\label{full-euler}
 \Xh_j^{(n+1)}=\Xh_j^{(n)}-\tau\nabla V(\Xh_j^{(n)})
 +\sqrt\tau\,g\big(A_j(\Xh^{(n)})\big)\mathbf Z_j^{(n)},
 \qquad j=1,\ldots,P,
\end{equation}
for every $n\ge0$, where the $\mathbf Z_j^{(n)}$ are
independent standard Gaussian vectors in $\R^d$.

{Using the batch signal from \eqref{ct:signals} in the same update gives}

\begin{equation}\label{batch-euler}
 \Xt_j^{(n+1)}=\Xt_j^{(n)}-\tau\nabla V(\Xt_j^{(n)})
 +\sqrt\tau\,g\big(B_{\xi_n,j}(\Xt^{(n)})\big)\mathbf Z_j^{(n)}.
\end{equation}
Both recursions are defined for all $n\ge0$. For a finite horizon $T=N_T\tau$, we observe steps $0\le n\le N_T$.
The same vector $\mathbf Z_j^{(n)}$ appears in both updates. This
specifies the synchronous coupling exactly; two implementations use
the same increment for each pair $(j,n)$.

The purpose of this section is to analyze the discrepancy between these
two discrete systems. For each particle, set $\mathbf e_j^{(n)}=\Xh_j^{(n)}-\Xt_j^{(n)}$.
Writing $\mathbf e^{(n)}=(\mathbf e_1^{(n)},\ldots,\mathbf e_P^{(n)})$,
we measure the mean-square error by
\begin{equation}\label{mean-square-error-definition}
 d^{(n)}=\E\normP{\mathbf e^{(n)}}^2
 =\E\left[\frac{1}{P}\sum_{j=1}^P|\mathbf{e}_j^{(n)}|^2\right].
\end{equation}

We use the common initial data and the filtration in \eqref{ct:filtration}. Both Euler configurations at step $n$ are $\mathcal H_n$-measurable, and the increments in \eqref{ct:increments} are independent of $\mathcal G_n$.

\subsection{Assumptions for the Euler comparison}\label{sec-finite-analysis}

For the finite-time Euler comparison, we use
Assumptions~\ref{a-model} and~\ref{a-coupling} of
Section~\ref{sec:assumptions}, including the bound
$0<\tau\le(1+\kappa^2)^{-1}$. For the uniform-in-time comparison,
we additionally impose the Euler conditions in Assumption~\ref{a-strong},
namely strong convexity \eqref{strong-v}, $2r>\alpha$, and the
step-size restriction \eqref{uniform-step-cap}.

Throughout the estimates, $C$ denotes a finite nonnegative constant that
may increase from one occurrence to the next. In the general case it
depends only on $d,\kappa,L_K,L_f,\sigma,f_0,b_0,M_0$.
In the strong-convexity estimates it may additionally depend on $r$, and
in the uniform $1/p$ error estimate on $(2r-\alpha)^{-1}$.
No such constant depends on $P,p,\tau,T,N_T$.

\subsection{Main comparison result}

\begin{theorem}\label{thm-finite}
Under Assumptions~\ref{a-model} and~\ref{a-coupling}, the mean-square
error between the Euler schemes \eqref{full-euler} and
\eqref{batch-euler} satisfies
\begin{equation}\label{finite-error-exp}
 {\max_{0\le n\le N_T}d^{(n)}
 \le\frac{C}{p}\big(e^{(2\kappa+4+2\alpha)T}-1\big).}
\end{equation}
This estimate holds with the same $C$ for every
$0<\tau\le(1+\kappa^2)^{-1}$ with $T/\tau\in\mathbb N$.
In particular, its exponential growth rate is fixed by the model
parameters and is independent of the actual step size.
If the Euler conditions in Assumption~\ref{a-strong} also hold, then
there is a constant $C$ independent of $P,p,\tau,T,N_T$ such that
\begin{equation}\label{uniform-error-main}
 {\sup_{n\ge0}d^{(n)}\le\frac{C}{p}.}
\end{equation}
The same constant applies to every step size in
\eqref{uniform-step-cap}. Its allowed parameter dependence is as
specified in Subsection~\ref{sec-finite-analysis}, including dependence
on $(2r-\alpha)^{-1}$.
\end{theorem}

\subsection{Euler stability, moment bounds, and one-step error growth}

{The batch sampling estimate used below is \eqref{ct:sampling}.}

\begin{lem}\label{lem-stability}
Under the gradient bound \eqref{lip-v} in Assumption~\ref{a-model},
the Euler map $x\mapsto x-\tau\nabla V(x)$ satisfies the stability
estimate
\begin{align}
 |x-y-\tau(\nabla V(x)-\nabla V(y))|^2
 &\le(1+2\kappa\tau+\kappa^2\tau^2)|x-y|^2.
 \label{euler-stability}
\end{align}
Under the additional Euler conditions in Assumption~\ref{a-strong},
the map satisfies the contraction estimate
\begin{equation}\label{euler-contraction}
 |x-y-\tau(\nabla V(x)-\nabla V(y))|
 \le(1-r\tau)|x-y|,\qquad 0\le1-r\tau\le1.
\end{equation}
\end{lem}

\begin{proof}
Expanding the squared difference and applying the Cauchy--Schwarz
inequality and \eqref{lip-v} gives \eqref{euler-stability}.

We now impose the additional Euler conditions in Assumption~\ref{a-strong}.
By the strong convexity of $V$ and the Lipschitz continuity of $\nabla V$,
every eigenvalue $\lambda$ of $D^2V(z)$ lies in $[r,\kappa]$.
Since $\tau\le 2/(r+\kappa)$ and $r\le\kappa$, we have
$\tau\le 1/r$ and
\begin{equation}
 -(1-r\tau)\le 1-\kappa\tau
 \le 1-\tau\lambda\le 1-r\tau.
\end{equation}
The Hessian is symmetric, so
$|(I-\tau D^2V(z))v|\le(1-r\tau)|v|$
for every $z,v\in\R^d$.

Applying the triangle inequality gives
\begin{equation}
\begin{aligned}
 &|x-y-\tau(\nabla V(x)-\nabla V(y))|\\
 &\quad=
 \left|\int_0^1
 \bigl(I-\tau D^2V(y+s(x-y))\bigr)(x-y)\,ds\right|\\
 &\quad\le
 \int_0^1
 \left|\bigl(I-\tau D^2V(y+s(x-y))\bigr)(x-y)\right|\,ds\\
 &\quad\le (1-r\tau)|x-y|.
\end{aligned}
\end{equation}
This proves \eqref{euler-contraction}.
\end{proof}

\begin{lem}\label{lem-moments}
Let $\mathbf X^{(n)}$ denote either Euler configuration $\Xh^{(n)}$
or $\Xt^{(n)}$. Under Assumptions~\ref{a-model} and~\ref{a-coupling},
its second moment satisfies
\begin{equation}\label{finite-moment}
 m_n:=\E\normP{\mathbf X^{(n)}}^2
 \le C e^{(2\kappa+3)t_n}.
\end{equation}
If the Euler conditions in Assumption~\ref{a-strong} also hold, then
$\sup_{n\ge0}m_n\le C$.
\end{lem}

\begin{proof}
Fix one of the two systems and use $\mathbf X^{(n)}$ for its
configuration throughout this proof. We first prove
\eqref{finite-moment} using only Assumptions~\ref{a-model} and~\ref{a-coupling}.
At step $n$, let $S_j=A_j$ for
the full-particle system and $S_j=B_{\xi_n,j}$ for the random batch
system. The dependence of $S_j$ on the current partition is suppressed
in the notation.

Since $K(0)=0$ and $K$ is $L_K$-Lipschitz, $|K(x-y)|\le L_K(|x|+|y|)$.
Thus, for every fixed configuration and partition,
\begin{equation}
\begin{aligned}
 |A_j(\bx)|&\le L_K|\bx_j|+\frac{L_K}{P-1}\sum_{k=1,\,k\ne j}^P|\bx_k|,\\
 |B_{\xi,j}(\bx)|&\le L_K|\bx_j|+\frac{L_K}{p-1}\sum_{k\in C_\xi(j),\,k\ne j}|\bx_k|.
\end{aligned}
\end{equation}
{Averaging the batch inequality uses \eqref{ct:counting} with $b_k=|\bx_k|$.}

For the full signal, each $|\bx_k|$ similarly occurs $P-1$ times.
Consequently, for either signal,
\begin{equation}\label{signal-growth}
 \frac1P\sum_j|S_j(\bx)|\le\frac{2L_K}{P}\sum_j|\bx_j|.
\end{equation}
We next justify finiteness of the moments and derive their recursion.
Conditional on $\mathcal G_n$, the configuration and the diffusion
coefficients are fixed, whereas $\mathbf Z_j^{(n)}$ has mean zero and
expected squared norm $d$. Expanding the Euler update therefore gives
\begin{equation}\label{moment-conditional-identity}
\begin{aligned}
 \E\bigl[|\mathbf X_j^{(n+1)}|^2\mid\mathcal G_n\bigr]
 &=|\mathbf X_j^{(n)}-\tau\nabla V(\mathbf X_j^{(n)})|^2\\
 &\quad+\tau d\,g(S_j(\mathbf X^{(n)}))^2.
\end{aligned}
\end{equation}
Here the mixed term vanishes by the conditional mean-zero property.
The bounds $|\nabla V(x)|\le b_0+\kappa|x|$ and
$g(u)^2\le2(f_0+\sigma)+2L_f|u|$, together with
\eqref{signal-growth}, show that the right-hand side has finite
expectation whenever $m_n<\infty$. Since $m_0\le M_0$, induction
proves finiteness at every step.

Cauchy--Schwarz for the particle average, followed by Jensen's
inequality for the square root, yields
\begin{equation}
 \E\left[\frac1P\sum_j|\mathbf X_j^{(n)}|\right]
 \le\E\left[\left(\frac1P\sum_j|\mathbf X_j^{(n)}|^2\right)^{1/2}\right]
 \le\sqrt{m_n}.
\end{equation}
Using this inequality and \eqref{signal-growth}, we obtain
\begin{equation}\label{diffusion-moment}
\begin{aligned}
 \frac dP\sum_j\E g(S_j(\mathbf X^{(n)}))^2
 &\le2d(f_0+\sigma)+\frac{2dL_f}{P}\sum_j\E|S_j(\mathbf X^{(n)})|\\
 &\le2d(f_0+\sigma)+\frac{4dL_fL_K}{P}\sum_j\E|\mathbf X_j^{(n)}|\\
 &\le2d(f_0+\sigma)+4dL_fL_K\sqrt{m_n}.
\end{aligned}
\end{equation}
For the drift, \eqref{lip-v} gives $|\nabla V(x)|\le b_0+\kappa|x|$.
Cauchy--Schwarz and $(a+b)^2\le2a^2+2b^2$ then give
\begin{equation}
 -x\cdot\nabla V(x)\le\kappa|x|^2+b_0|x|,
 \qquad |\nabla V(x)|^2\le2\kappa^2|x|^2+2b_0^2.
\end{equation}
In particular, expansion of the deterministic update gives
\begin{equation}
\begin{aligned}
 |x-\tau\nabla V(x)|^2
 &=|x|^2-2\tau x\cdot\nabla V(x)+\tau^2|\nabla V(x)|^2\\
 &\le(1+2\kappa\tau+2\kappa^2\tau^2)|x|^2
       +2b_0\tau|x|+2b_0^2\tau^2.
\end{aligned}
\end{equation}
Taking expectations in \eqref{moment-conditional-identity}, averaging
over $j$, and using \eqref{diffusion-moment}, we conclude that
\begin{equation}
\begin{aligned}
 m_{n+1}
 &\le(1+2\kappa\tau+2\kappa^2\tau^2)m_n
       +(2b_0+4dL_fL_K)\tau\sqrt{m_n}\\
 &\qquad+\big(2d(f_0+\sigma)+2b_0^2\tau\big)\tau.
\end{aligned}
\end{equation}
Write $a=2b_0+4dL_fL_K$. Young's inequality gives
$a\sqrt{m_n}\le m_n+a^2/4$. Applying this bound and the step-size
conditions $\tau\le1$ and $\kappa^2\tau\le1$ yields
\begin{equation}\label{moment-recursion-finite}
 m_{n+1}\le[1+(2\kappa+3)\tau]m_n
 +\left[2d(f_0+\sigma)+2b_0^2
                  +\frac{(2b_0+4dL_fL_K)^2}{4}\right]\tau.
\end{equation}
To make the iteration explicit, set $c=2\kappa+3$ and
$b_{\mathrm{mom}}=2d(f_0+\sigma)+2b_0^2+a^2/4$. Since $m_0\le M_0$,
\begin{equation}
\begin{aligned}
 m_n&\le(1+c\tau)^nM_0+b_{\mathrm{mom}}\tau\sum_{k=0}^{n-1}(1+c\tau)^k\\
 &= (1+c\tau)^nM_0+\frac{b_{\mathrm{mom}}}{c}\bigl((1+c\tau)^n-1\bigr)\\
 &\le\left(M_0+\frac{b_{\mathrm{mom}}}{c}\right)e^{ct_n}.
\end{aligned}
\end{equation}
This proves \eqref{finite-moment} with
\begin{equation}
 C=M_0+\frac{2d(f_0+\sigma)+2b_0^2+(2b_0+4dL_fL_K)^2/4}
                      {2\kappa+3}.
\end{equation}

For the uniform-in-time moment bound, we now impose the additional
Euler conditions in Assumption~\ref{a-strong}. Applying \eqref{euler-contraction}
with $y=0$ and then the triangle inequality gives
\begin{equation}
\begin{aligned}
 |x-\tau\nabla V(x)|
 &\le|x-\tau(\nabla V(x)-\nabla V(0))|+\tau|\nabla V(0)|\\
 &\le(1-r\tau)|x|+\tau b_0.
\end{aligned}
\end{equation}
Since $0\le1-r\tau\le1$, squaring yields
\begin{equation}
 |x-\tau\nabla V(x)|^2
 \le(1-r\tau)^2|x|^2+2b_0\tau|x|+b_0^2\tau^2.
\end{equation}
Using \eqref{moment-conditional-identity} and
\eqref{diffusion-moment} again, we obtain
\begin{equation}
\begin{aligned}
 m_{n+1}
 &\le(1-r\tau)^2 m_n+(2b_0+4dL_fL_K)\tau\sqrt{m_n}\\
 &\qquad+\big(2d(f_0+\sigma)+b_0^2\tau\big)\tau.
\end{aligned}
\end{equation}
Since $\tau\le1/r$, $(1-r\tau)^2\le1-r\tau$.
Young's inequality now takes the form
$a\sqrt{m_n}\le(r/2)m_n+a^2/(2r)$. Combining these two bounds
and using $\tau\le1$ gives
\begin{equation}\label{moment-recursion-strong}
 m_{n+1}\le(1-r\tau/2)m_n
 +\left[2d(f_0+\sigma)+b_0^2
                  +\frac{(2b_0+4dL_fL_K)^2}{2r}\right]\tau.
\end{equation}
Set $D_r=2d(f_0+\sigma)+b_0^2+a^2/(2r)$ and
$q=1-r\tau/2\in[0,1)$. Iterating the preceding inequality gives
\begin{equation}
 m_n\le q^nM_0+D_r\tau\frac{1-q^n}{1-q}
 =q^nM_0+(1-q^n)\frac{2D_r}{r}
 \le\max\left\{M_0,\frac{2D_r}{r}\right\}.
\end{equation}
Thus the uniform bound holds with
\begin{equation}\label{moment-constant-strong}
 C=\max\left\{M_0,\frac2r\left[
  2d(f_0+\sigma)+b_0^2+\frac{(2b_0+4dL_fL_K)^2}{2r}
 \right]\right\}.
\end{equation}
All displayed constants are independent of the actual step size.
\end{proof}

To express the noise contribution in the error identity, put
\begin{equation}\label{nu-definition}
 h_j^{(n)}=g(A_j(\Xh^{(n)}))-g(B_{\xi_n,j}(\Xt^{(n)})),
 \qquad \nu_n=\frac dP\sum_j\E|h_j^{(n)}|^2.
\end{equation}

\begin{lem}\label{lem-recursion}
Suppose the coefficient conditions in Assumption~\ref{a-model} and the
coupling in Assumption~\ref{a-coupling} hold. For every $\tau>0$,
the mean-square error satisfies the one-step identity
\begin{equation}\label{exact-recursion}
 d^{(n+1)}=\frac1P\sum_j\E\left|
 \mathbf e_j^{(n)}-\tau\big(\nabla V(\Xh_j^{(n)})
                            -\nabla V(\Xt_j^{(n)})\big)
 \right|^2+\tau\nu_n.
\end{equation}
For every $\varepsilon>0$,
\begin{equation}\label{nu-bound}
 \nu_n\le(1+\varepsilon)\alpha d^{(n)}
 +\frac{2(1+\varepsilon^{-1})\alpha}{p}
                                      \E\normP{\Xh^{(n)}}^2.
\end{equation}
Here $\varepsilon$ is a freely chosen parameter of Young's inequality,
not an additional assumption on the systems.
\end{lem}

\begin{proof}
Subtract the two updates and condition on $\mathcal G_n$.
The Gaussian increment has conditional mean zero and conditional expected squared
norm $d$. The cross term vanishes exactly, and taking the unconditional expectation and averaging over $j$ gives \eqref{exact-recursion}.
At the signal level, use
\begin{equation}\label{key-split}
\begin{aligned}
 A_j(\Xh^{(n)})-B_{\xi_n,j}(\Xt^{(n)})
 &=\big[A_j(\Xh^{(n)})-B_{\xi_n,j}(\Xh^{(n)})\big]\\
 &\quad+\big[B_{\xi_n,j}(\Xh^{(n)})
                         -B_{\xi_n,j}(\Xt^{(n)})\big].
\end{aligned}
\end{equation}
Given $\mathcal H_n$, the configuration $\Xh^{(n)}$ is fixed and
the current partition is sampled uniformly. By \eqref{ct:sampling}, the conditional
expectation of the squared particle norm of the first bracket is at most
$(8L_K^2/p)\normP{\Xh^{(n)}}^2$. For the second bracket,
\eqref{ct:signal-stability} bounds the squared particle norm by
$4L_K^2\normP{\mathbf e^{(n)}}^2$ for every realization.
Taking expectations gives $(8L_K^2/p)\E\normP{\Xh^{(n)}}^2$
and $4L_K^2d^{(n)}$, respectively. Apply
\begin{equation}
 |u+v|^2\le(1+\varepsilon^{-1})|u|^2+(1+\varepsilon)|v|^2
\end{equation}
to the brackets in this order. Multiplication by $dL_f^2/(2\sigma)$,
using {\eqref{ct:signal-stability}}, gives \eqref{nu-bound}. The signal sampling bias is zero by
{\eqref{ct:sampling}}.
\end{proof}

\subsection{Proof of the Euler comparison theorem}

\begin{proof}[Proof of Theorem~\ref{thm-finite}]
Take $\varepsilon=1$ in \eqref{nu-bound} and use
\eqref{euler-stability}, $\kappa^2\tau\le1$, and \eqref{finite-moment}.
The exact identity \eqref{exact-recursion} gives
\begin{equation}\label{error-recursion-finite}
 d^{(n+1)}\le[1+(2\kappa+1+2\alpha)\tau]d^{(n)}
                     +\frac{C\tau}{p}e^{(2\kappa+3)t_n}.
\end{equation}
Starting from $d^{(0)}=0$, iteration and $1+u\le e^u$ yield
\begin{equation}
\begin{aligned}
 d^{(n)}
 &\le\frac{C\tau}{p}\sum_{k=0}^{n-1}
    [1+(2\kappa+1+2\alpha)\tau]^{n-1-k}
                                       e^{(2\kappa+3)k\tau}\\
 &\le\frac{C}{p}t_n e^{(2\kappa+3+2\alpha)t_n}
 \le\frac{C}{p}\big(e^{(2\kappa+4+2\alpha)t_n}-1\big).
\end{aligned}
\end{equation}
For the middle inequality, both rates in each summand are at most
$2\kappa+3+2\alpha$. The last inequality uses
$t\le e^t-1$ and the nonnegativity of this rate.
Taking the maximum over $t_n\le T$ proves the claim, with no constant
depending on $\tau$.

We now prove the uniform-in-time estimate under the additional Euler
conditions in Assumption~\ref{a-strong}.
With $C$ as in \eqref{moment-constant-strong}, Lemma~\ref{lem-moments}
gives $\sup_{n\ge0}\E\normP{\Xh^{(n)}}^2\le C$.
For $\alpha>0$, take in \eqref{nu-bound}
$\varepsilon=(2r-\alpha)/(4\alpha)>0$.
Using \eqref{euler-contraction} in the exact identity gives
\begin{equation}\label{error-recursion-strong}
\begin{aligned}
 d^{(n+1)}
 &\le\big[(1-r\tau)^2+(1+\varepsilon)\alpha\tau\big]d^{(n)}
                 +\frac{2C(1+\varepsilon^{-1})\alpha}{p}\tau
                 \\
 &\le\left[1-\frac{2r-\alpha}{2}\tau\right]d^{(n)}
     +\frac{2C\alpha}{p}\left(1+\frac{4\alpha}{2r-\alpha}\right)\tau.
\end{aligned}
\end{equation}
Indeed, $(1+\varepsilon)\alpha=\alpha+(2r-\alpha)/4$ and
$r^2\tau\le(2r-\alpha)/4$ by \eqref{uniform-step-cap}.
The last recursion coefficient lies in $[0,1)$ because
$2r-\alpha\le2r$ and $\tau\le1/r$.
Induction from $d^{(0)}=0$, or summation of the geometric series, gives
\begin{equation}\label{uniform-error-explicit}
 \sup_{n\ge0}d^{(n)}
 \le\frac{4C\alpha(2r+3\alpha)}{p(2r-\alpha)^2}.
\end{equation}
This makes explicit the dependence of the error bound on
the positive gap $2r-\alpha$ and proves \eqref{uniform-error-main}. If $\alpha=0$, \eqref{nu-bound} gives
$\nu_n=0$. The exact identity and $d^{(0)}=0$ then imply $d^{(n)}=0$ by
induction, so the conclusion holds as well.
\end{proof}

\begin{rem}[The role of the step size]
The estimates give mean-square order $1/p$, or root-mean-square order
$1/\sqrt p$, uniformly over all sufficiently small $\tau$.
For the finite-horizon estimate under Assumptions~\ref{a-model} and~\ref{a-coupling},
it suffices to take $0<\tau\le(1+\kappa^2)^{-1}$, with
$T/\tau\in\mathbb N$. For the uniform-in-time estimate under the
additional Euler conditions in Assumption~\ref{a-strong}, take
\begin{equation}
 0<\tau\le\tau_0(r,\kappa,\alpha)
 =\min\left\{\frac{1}{1+\kappa^2},\frac{2}{r+\kappa},
              \frac{2r-\alpha}{4r^2}\right\}.
\end{equation}
Both step-size bounds depend only on the model parameters and are
independent of $p$. In particular, no additional restriction of the
form $\tau\lesssim p^{-\beta}$ is required.
There is no additive $C\tau$ term: both systems use the same Euler
discretization, and only their mutual discrepancy is being estimated.
\end{rem}

\section{Numerical experiments}\label{sec-experiments}

This section studies the behaviour of the numerical solution, by using the random batch method, to the signal-dependent Keller-Segel system, where the interaction kernel is singular. In the experiments below, the signal is generated by a Green kernel with a logarithmic singularity at the origin, which falls outside the global Lipschitz framework of the preceding analysis. Together with the choice of vanishing background diffusion, this setting extends the numerical investigation beyond the assumptions of the proved error estimates. We examine how the total mass and the choice of interactions in the whole space or on a periodic domain affect the evolution of the particle distribution, with particular attention to core concentration and tail spreading.

The section is organized as follows. Section~\ref{sec:exp-mass} reviews theoretical results on bounded domains and presents numerical examples of concentration associated with supercritical-mass blow-up.
Section~\ref{sec:exp-long} derives the whole-space second-moment identity and compares the two geometries numerically.

\subsection{Bounded domains: mass and concentration}\label{sec:exp-mass}

We consider exponential motility, with no external potential and no
background diffusion. The continuum system underlying the experiments is
\begin{equation}\label{exp-continuum}
 \partial_t u=\Delta(ue^{-v}),\qquad -\Delta v+v=u,
 \qquad \int_\Omega u(x,t)\,dx=M,
\end{equation}
where $u$ is the mass density and $v$ is the signal.

For $d=2$ and non-flux boundary conditions, Fujie and Jiang in \cite{fujie2020global} proved that the solution is uniformly bounded in time when $M<M_{\mathrm c}$, where $M_{\mathrm c}=8\pi$ on a disk with radially symmetric initial data and $M_{\mathrm c}=4\pi$ for any other case.
For certain initial distributions with supercritical mass, infinite-time
blow-up occurs: the maximum density grows without bound as time tends
to infinity, although the solution remains classical at every finite
time. Furthermore, they also established in \cite{fujie2020comparison}  the same critical-mass
phenomenon for the fully parabolic system, in which the signal
instead satisfies $\partial_t v-\Delta v+v=u$. These results motivate us to do the experiments
below, which use the parabolic--elliptic system \eqref{exp-continuum}.

In our experiments, we set the computational domain as $\Omega=[-L/2,L/2]^2$ where $L=10$ and the radial bubble $\rho_a(x):=\frac{a^2}{\pi(a^2+|x|^2)^2}$ as the initial distribution, where $a=0.25$, with different initial masses \(M=20,35,50\):
\begin{equation}\label{exp-periodic-initial}
\begin{aligned}
 u_0(x)=M\sum_{k\in\mathbb Z^2}\rho_a(x+Lk), \quad x\in\Omega.
\end{aligned}
\end{equation}
For this centrosymmetric initial distribution, we apply periodic wrapping to particles that cross the boundaries.

We use $P=2^{18}$ particles, batch size
$p=16$, time step $\tau=4 \times 10^{-3}$, and final time $T=200$.
Initial particles are sampled independently from the initial distribution \(\rho_a\).

The total mass enters the dynamics through the effective interaction
kernel $K_M(x)=M G_L(x)$, where $G_L$ is the periodic Green kernel of
$-\Delta+I$.

At each time step, the batch signal is
\begin{equation}
\begin{aligned}
 S_j^{(n)}
 &=\frac{1}{p-1}\sum_{k\in C_{\xi_n}(j),\,k\ne j}
 K_M\bigl(\Xt_j^{(n)}-\Xt_k^{(n)}\bigr)\\
 &=\frac{M}{p-1}\sum_{k\in C_{\xi_n}(j),\,k\ne j}
 G_L\bigl(\Xt_j^{(n)}-\Xt_k^{(n)}\bigr).
\end{aligned}
\end{equation}
The particle positions are updated by
\begin{equation}\label{exp-rbm-update}
 \Xt_j^{(n+1)}
 =
 \Xt_j^{(n)}
 +\sqrt{2\tau e^{-S_j^{(n)}}}\,\mathbf Z_j^{(n)},
 \qquad \mathbf Z_j^{(n)}\sim\mathcal N(0,I_2),
\end{equation}
where periodic wrapping is applied at the boundaries.

\begin{figure}
 \includegraphics[width=\linewidth]{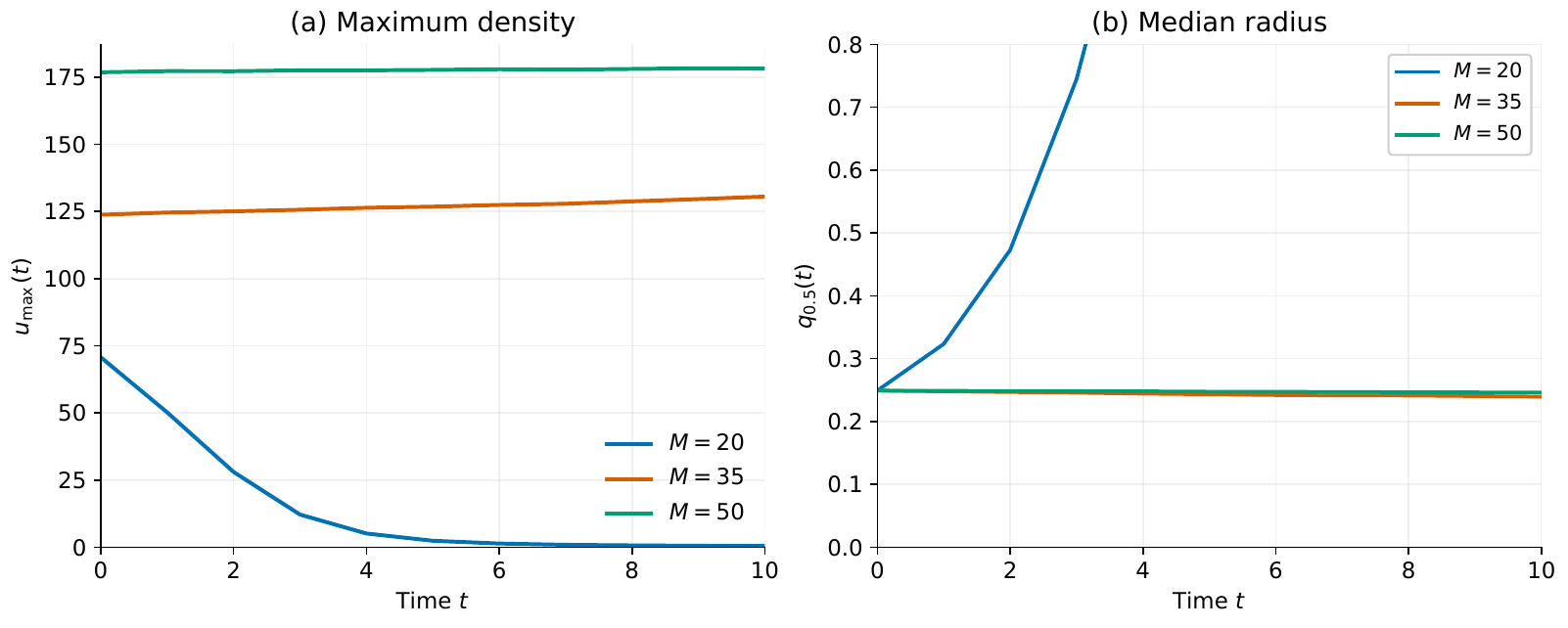}
 \caption{Evolution for $M=20,35,50$ over $0\le t\le10$.
 (a) Estimated maximum density. (b) Median radius $q_{0.5}(t)$.}
 \label{fig:exp-mass-short}
\end{figure}

\begin{figure}
 \includegraphics[width=\linewidth]{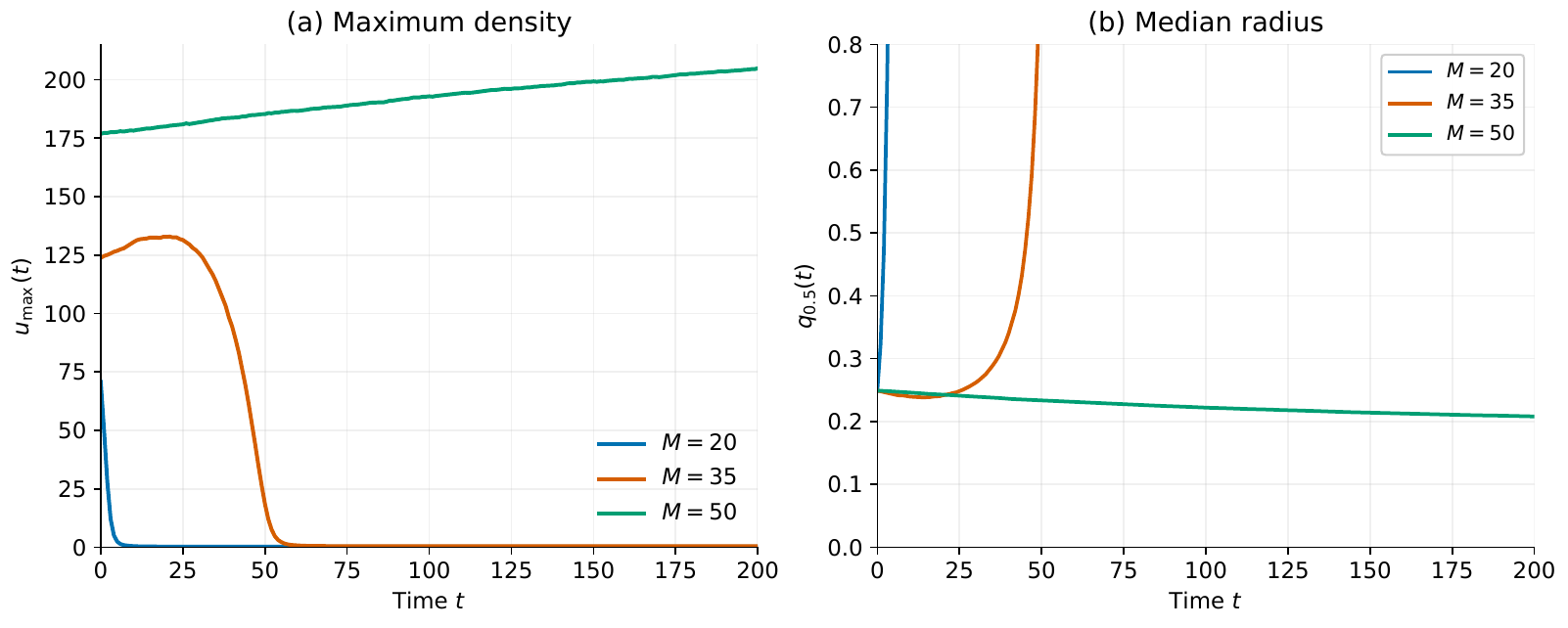}
 \caption{Evolution for $M=20,35,50$ over $0\le t\le200$.
 (a) Estimated maximum density. (b) Median radius $q_{0.5}(t)$.}
 \label{fig:exp-mass-long}
\end{figure}

To describe the evolution, let $q_\theta(t)$ be the radius enclosing
a fraction $\theta$ of the particles around the origin, computed
from centered periodic representatives. We estimate these quantiles
using a radial histogram with $N_\text{bin}=10^3$ bins. The maximum density $u_\text{max}$ is estimated by a two-dimensional histogram using all particles in the centered periodic cell, with $128$ grids in each coordinate direction and a periodic Gaussian smoothing with bandwidth
$h=L/128$.

Figures~\ref{fig:exp-mass-short} and~\ref{fig:exp-mass-long}
show the estimated maximum density $u_\text{max}(t)$ and the median radius $q_{0.5}(t)$ over
$0\le t\le10$ and $0\le t\le200$.

The simulation exhibits three distinct patterns. For $M=20$,
the maximum density decreases and the radial quantiles increase,
indicating outward spreading toward the uniform distribution on $\Omega$.
For $M=35$, the maximum density initially increases while the
outer mass spreads, followed by a decline in the maximum density
and an approach to the uniform distribution on $\Omega$.
For $M=50$, the maximum density exhibits approximately linear
growth over the longer observation interval, while the radial quantiles decrease, indicating sustained concentration near
the origin, consistent with the finite-time behavior observed along a solution undergoing infinite-time blow-up.

The different behaviors can also be interpreted through the free energy:
\begin{equation}\label{exp-free-energy}
 \mathcal E[u]
 :=\int_\Omega u\log u\,dx
 -\frac12\int_\Omega u(I-\Delta)^{-1}u\,dx.
\end{equation}
Along smooth positive solutions of
\eqref{exp-continuum}, periodic integration by parts gives
\begin{equation}\label{exp-energy-dissipation}
 \frac{d}{dt}\mathcal E[u(t)]
 =-\int_\Omega ue^{-v}
   \left|\nabla(\log u-v)\right|^2\,dx
 \le0.
\end{equation}

\begin{figure}
 \includegraphics[width=\linewidth]{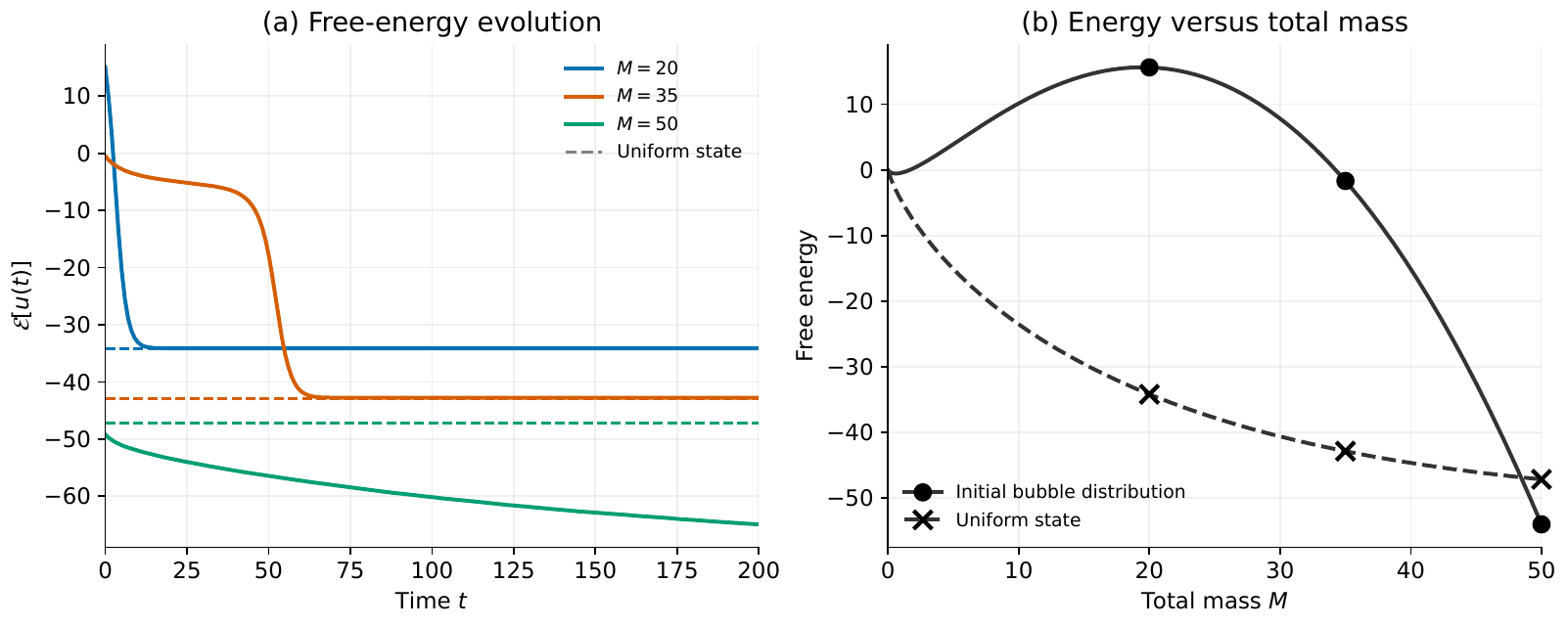}
 \caption{Free-energy comparison.
 (a) Computed free-energy evolution for $M=20,35,50$ over
 $0\le t\le200$. Dashed horizontal lines indicate the free energy of the corresponding
 uniform steady state.
 (b) Free energies of the initial bubble distribution
 and the uniform state as functions of $M$.}
 \label{fig:exp-energy}
\end{figure}

For the uniform steady state $u=v=M/L^2$, the energy is
\begin{equation}\label{exp-uniform-energy}
 \mathcal E_{0}(M)
 =M\log\frac{M}{L^2}-\frac{M^2}{2L^2}.
\end{equation}
Figure~\ref{fig:exp-energy} compares the computed energy evolution
with this uniform steady state. For $M=20$ and $M=35$, the energy
approaches the corresponding uniform-state value as the particles
spread. For $M=50$, the initial energy is already below the
uniform-state value and decreases further during the simulation.
Thus, for the continuum system, energy dissipation excludes
convergence of this initial distribution to the uniform steady state.
The energy evolution thus complements the density and radius
diagnostics, supporting the observed approach to a nearly uniform
distribution for $M=20,35$ and sustained concentration for $M=50$.

\subsection{The whole space: moment growth and domain comparison}\label{sec:exp-long}

In this subsection, we compare whole-space and bounded-domain
dynamics. In the whole space, the second moment increases in time,
so core concentration must be accompanied by sufficient tail
spreading. We then examine these contrasting behaviors numerically.

The whole-space system has a simple constraint on its evolution that
distinguishes it from bounded-domain dynamics. Let $u$ solve
\eqref{exp-continuum} on $\R^d$ with mass $M>0$, finite second moment,
and sufficient regularity and decay to justify the following integrations
by parts. Set $h=ue^{-v}$ and define the mass-normalized second moment
\begin{equation}\label{exp-continuum-moment}
 m_2(t)=\frac1M\int_{\R^d}|x|^2u(x,t)\,dx.
\end{equation}
Since there are no boundary contributions at infinity, two integrations
by parts give
\begin{equation}\label{exp-moment-growth}
\begin{aligned}
 \frac{d}{dt}m_2(t)
 &=\frac1M\int_{\R^d}|x|^2\Delta h\,dx
 =-\frac2M\int_{\R^d}x\cdot\nabla h\,dx\\
 &=\frac{2d}{M}\int_{\R^d}h\,dx
 =\frac{2d}{M}\int_{\R^d}ue^{-v}\,dx>0.
\end{aligned}
\end{equation}
While on a reflecting bounded domain with $\partial_\nu h=0$, the system yields
\begin{equation}\label{exp-bounded-moment}
 \frac{d}{dt}\left(\frac1M\int_\Omega |x|^2u\,dx\right)
 =\frac{2d}{M}\int_\Omega h\,dx
 -\frac2M\int_{\partial\Omega}(x\cdot\nu)h\,dS,
\end{equation}
which means that the monotonicity of the second moment in the whole-space case does not valid anymore. Hence the natural comparison is between core concentration and tail
spreading in these two cases.

For this comparison, we use $M=50$, $P=2^{18}$ particles, batch size
$p=16$, and the bubble initial distribution with $a=0.25$.
Both simulations use time step $\tau=0.02$ and final time $T=600$.
The whole-space simulation uses the Green kernel of $-\Delta+I$
on $\R^2$ without periodic wrapping, whereas the bounded-domain
simulation uses the periodic Green kernel on the square of side
length $L=10$. In the whole space, the Green kernel of $-\Delta+I$ is
$G_\infty(x)=K_0(|x|)/(2\pi)$ for $x\ne0$, where $K_0$ is the
modified Bessel function of the second kind of order zero. For the periodic domain, the Green kernel
has the Fourier representation
$G_L(x)=L^{-2}\sum_{k\in\mathbb Z^2}
\exp(2\pi\mathrm{i}k\cdot x/L)/(1+4\pi^2|k|^2/L^2)$.
We precompute a grid approximation of $G_L$ on a periodic
$H\times H$ grid with $H=1024$, and then obtain the values at particle positions by periodic bilinear interpolation. In both simulations, self-interactions are excluded, and the
batch signal is computed with the normalization $M/(p-1)$.
The particle update follows \eqref{exp-rbm-update}, with
periodic wrapping applied only in the bounded-domain simulation.

\begin{figure}
 \includegraphics[width=\linewidth]{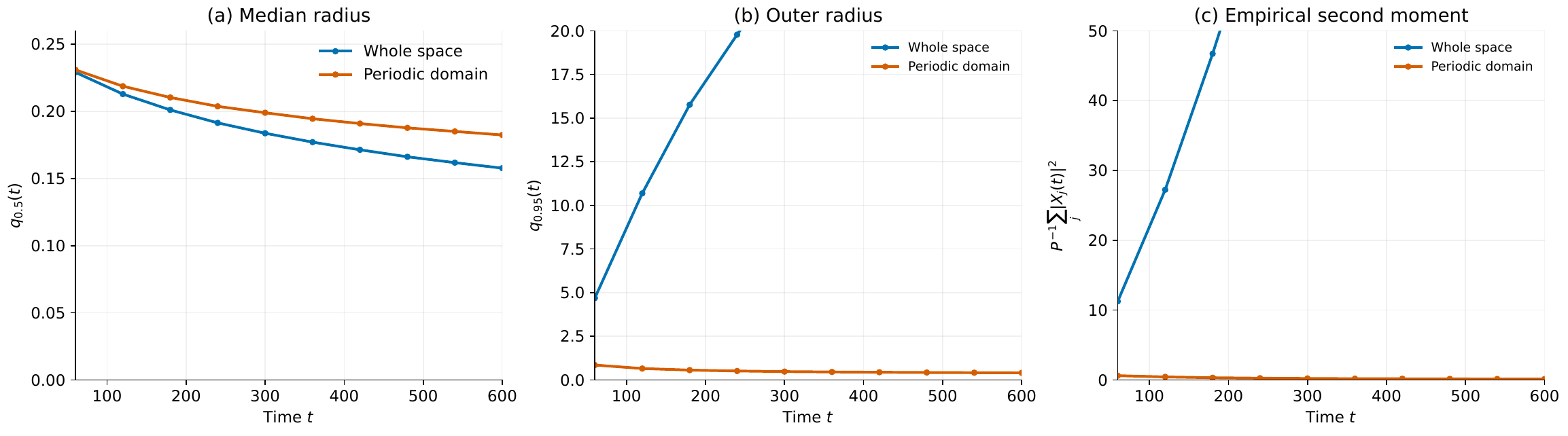}
 \caption{Comparison of whole-space and periodic-domain dynamics
 for $M=50$ over the recorded interval:
 (a) median radius $q_{0.5}(t)$;
 (b) outer quantile $q_{0.95}(t)$;
 (c) empirical second moment.
 }
 \label{fig:exp-domain-comparison}
\end{figure}

Figure~\ref{fig:exp-domain-comparison} compares the median radius
$q_{0.5}(t)$, the outer quantile $q_{0.95}(t)$, and the empirical
second moment $P^{-1}\sum_{j=1}^P|\Xt_j(t)|^2$ in the whole space and bounded domain cases.
Whole-space radii and second moments are computed from the particle
positions without wrapping, whereas their periodic counterparts
use representatives in the centered cell.

The median radius decreases in both cases, indicating increasing concentration of the inner half of the mass.
The outer mass behaves completely differently. In the whole space,
$q_{0.95}(t)$ increases in time, showing that core concentration coexists with substantial
outward spreading of the tail. In the periodic domain,
$q_{0.95}(t)$ decreases together with the median radius,
indicating concentration across both the central and outer
regions of the wrapped particle distribution.

The empirical second moment further distinguishes these behaviors.
It increases in the whole-space simulation despite the decreasing
median radius, showing that the expanding tail dominates this
global measure of spatial spread. In the periodic simulation,
the wrapped second moment decreases.
Together, these phenomena illustrate simultaneous core
concentration and tail spreading in the whole space, in contrast
to the behavior observed in the periodic domain.

\section{Conclusion}
We analyzed the random batch method for interacting particle systems
whose diffusion coefficients depend on a signal generated by particle
interactions. For globally Lipschitz interaction kernels and positive
background diffusion, we established finite-time mean-square error
bounds for the random batch approximation, both in continuous time
and after Euler discretization. For an external potential with strong convexity constant $r>\alpha$,
the continuous-time mean-square error is bounded by $C(p^{-1}+\tau)$
uniformly in time. For the Euler schemes, $2r>\alpha$ and the stated
step-size restriction yield a uniform bound of $C/p$. Our numerical experiments with a logarithmically singular
Green kernel and zero background diffusion illustrated how the total
mass affects concentration on a periodic domain and how a concentrating
core can coexist with a spreading tail in the whole space.

A direction for future work is to establish convergence of the random
batch system to the full particle system when the interaction kernel
$K$ is singular. The logarithmic Green kernel used in our experiments
is a natural first case. Its singularity makes the batch signal
sensitive to close particle pairs. Quantifying their contribution
to the mean-square error would provide a basis for extending the
convergence analysis to this setting.


\bibliographystyle{amsplain}
\bibliography{references}

\end{document}